\documentclass[11pt,letterpaper]{article}
\usepackage[margin=0.95in]{geometry}
\usepackage[T1]{fontenc}
\usepackage{lmodern,mathtools,amssymb,amsthm,microtype,setspace}
\usepackage[round,authoryear]{natbib}
\usepackage{xcolor,needspace}
\definecolor{linkblue}{RGB}{22,67,114}
\definecolor{citegreen}{RGB}{35,102,78}
\definecolor{urlblue}{RGB}{0,91,150}
\usepackage[colorlinks,linkcolor=linkblue,citecolor=citegreen,urlcolor=urlblue]{hyperref}
\usepackage{bookmark}
\newcommand{\paperkeywords}{Log-concave measure, score function, differential entropy,
  optimal transport, Wasserstein distance, inverse logarithmic Sobolev inequality}
\hypersetup{pdftitle={The Entropy of the Score for Log-Concave Measures},
  pdfauthor={Haozhou Zhang},
  pdfsubject={A direct bound for the entropy of the score of a log-concave density},
  pdfkeywords={\paperkeywords}}
\newtheorem{theorem}{Theorem}
\newtheorem{lemma}{Lemma}
\numberwithin{equation}{section}
\newcommand{\R}{\mathbb R}
\newcommand{\E}{\mathbb E}
\newcommand{\dd}{\,\mathrm d}

\newcommand{\cov}{\operatorname{Cov}}
\newcommand{\tr}{\operatorname{tr}}
\newcommand{\familylink}{https://github.com/openai/math/blob/d8a83e95f2784780115951f4e26343f0de305676/preprints/A-sharp-entropy-bound-and-the-simplex-inequality-for-isotropic-constants-October-5-2026/isotropic-simplex.pdf}

\title{The Entropy of the Score for Log-Concave Measures}
\author{{\normalsize Haozhou Zhang}\\[1pt]
  Department of Mathematics and Statistics\\
  University of Idaho\\
  \href{mailto:zhan3063@vandals.uidaho.edu}{\texttt{zhan3063@vandals.uidaho.edu}}}
\date{}
\makeatletter
\renewcommand{\@maketitle}{%
  \vspace*{-2.65\baselineskip}%
  \begingroup\centering
    {\LARGE\@title\par}\vskip .5em
    {\small\begin{tabular}{@{}c@{}}\@author\end{tabular}\par}
  \endgroup\vskip -.5em}
\makeatother

\begin{document}
\maketitle
\setlength{\abovedisplayskip}{8pt plus 2pt minus 2pt}
\setlength{\belowdisplayskip}{7pt plus 2pt minus 2pt}
\setlength{\abovedisplayshortskip}{3pt}
\setlength{\belowdisplayshortskip}{5pt}

\begin{abstract}
We prove that the differential entropy of an isotropic log-concave random
vector is at least that of its score, with equality precisely in the
Gaussian case. We give a quantitative lower bound on the entropy gap
in terms of the quadratic Wasserstein distance between the law of
the vector and the standard Gaussian.
\end{abstract}
\begingroup
\small
\leftskip=\leftmargini \rightskip=\leftmargini plus 2em
\hyphenpenalty=10000
\par
\endgroup

\section{Introduction}
Let \(X\) be a log-concave random vector in \(\R^d\) with density \(f\),
and let \(Z=\nabla\log f(X)\) be its score. We write \(h(X)=-\E\log f(X)\)
for the differential entropy of \(X\) and set \(h(Z)=-\infty\) if \(Z\)
has no density.

For \(t>0\), the score of \(tX\) is \(Z/t\), so
\(h(Z/t)-h(tX)=h(Z)-h(X)-2d\log t\).
We therefore fix the covariance matrix \(\Sigma\) of \(X\) and ask how
large \(h(Z)-h(X)\) can be. For \(X\sim N(m,\Sigma)\), we have
\(Z=-\Sigma^{-1}(X-m)\), giving \(h(Z)-h(X)=-\log\det\Sigma\).

We show that the Gaussian attains the maximum. To quantify the deficit,
we compare the standardised law of \(X\) with \(\gamma_d=N(0,I)\)
in the quadratic Wasserstein distance \(W_2\).

\begin{theorem}\label{thm:score}
Let \(\mu_0\) be the law of
\(\Sigma^{-1/2}(X-\E X)\). Then
\begin{equation}\label{eq:main}
 \delta(X)\coloneqq h(X)-h(Z)-\log\det\Sigma
 \ge \frac{1}{2d}\,W_2^4(\mu_0,\gamma_d).
\end{equation}
In particular, \(h(Z)\le h(X)-\log\det\Sigma\), with equality if and only
if \(X\) is Gaussian.
\end{theorem}

Write \(f=e^{-V}\), where \(V\) is convex and may take the value \(+\infty\).
Since \(Z=-\nabla V(X)\) and reflection preserves entropy, the change of
variables \(x\mapsto\nabla V(x)\) gives
\begin{equation}\label{eq:area}
 h(Z)-h(X)=\E\log\det D^2V(X).
\end{equation}
For smooth \(V\) with positive definite Hessian, this follows from
injectivity of \(\nabla V\). In general we use the Alexandrov Hessian
and set \(\log 0=-\infty\). We justify this identity in
Section~\ref{sec:general}.

The inverse logarithmic Sobolev inequality of \citet{inverse}, extended
by \citet{general} to all log-concave densities, gives the upper bound
\(d\log(2\pi e)-2h(X)\) in \eqref{eq:area}. For isotropic \(X\)
(\(\E X=0\), \(\Sigma=I\)), this is twice the relative entropy of its
law with respect to \(\gamma_d\), hence nonnegative.
Theorem~\ref{thm:score} amounts to the sharper bound
\begin{equation}\label{eq:hessian}
 \E\log\det D^2V(X)\le -\log\det\Sigma-\frac{1}{2d}W_2^4(\mu_0,\gamma_d),
\end{equation}
which is strictly negative in the isotropic case unless \(X\) is Gaussian.

To relate the Hessian to \(W_2\), we use optimal transport from
\(\gamma_d\) to an affine image of the law of \(X\). We differentiate
the Jacobian matrix of the transport and integrate by parts using
its inverse. We therefore first assume \(V\in C^\infty(\R^d)\) and
\(cI\preceq D^2V\preceq CI\) for some \(0<c\le C<\infty\). The transport
is then smooth and both matrices are bounded. Neither constant enters
\eqref{eq:hessian}. In Section~\ref{sec:general} we pass this bound to general
densities by approximation without assuming convergence of the score entropies.

\section{Reduction to a transport estimate}\label{sec:normalisation}
We may centre \(X\) by translation. For \(Y=BX\) with \(B\) invertible,
write \(A=\cov Y\) and let \(e^{-U}\) be the density of \(Y\).
The score of \(Y\) is \(B^{-\top}Z\), so
\[
 \delta(X)=\delta(Y)=-\E\log\det D^2U(Y)-\log\det A .
\]
To relate the covariance term to a squared transport distance, let
\(G\sim\gamma_d\). We have
\(\log\det A\le\tr(A-I)=\E|Y|^2-\E|G|^2\).
This difference of second moments equals the mean squared
displacement if \(\E\langle Y-G,G\rangle=0\).

Let \(T\) be the Brenier map from \(\gamma_d\) to the law of \(Y\).
For \(Y=T(G)\) we impose the stronger condition \(\E[(Y-G)G^\top]=0\).
This removes every linear term from the Hermite expansion of \(T(G)-G\),
giving a factor of \(1/2\) in the Poincar\'e estimate below.
Since \(Y\) is centred, the identity is then the best affine approximation
to \(T\) in \(L^2(\gamma_d)\), and
\begin{equation}\label{eq:displace}
 A-I=\E[(Y-G)(Y-G)^\top],\qquad \tr(A-I)=\E|Y-G|^2 .
\end{equation}
Consequently, the displacement bound
\begin{equation}\label{eq:cost}
 -\E\log\det D^2U(Y)\ge\E|Y-G|^2
\end{equation}
would give \(\delta(X)\ge\tr(A-I)-\log\det A\).

To estimate this remainder, put \(s=d^{-1}\log\det A\). By
\eqref{eq:displace}, \(A\succeq I\), so \(s\ge0\). The arithmetic--geometric
mean inequality gives
\[
 \tr(A-I)-\log\det A\ge d(e^s-1-s)\ge\frac{(\log\det A)^2}{2d}.
\]
Thus \eqref{eq:main} follows if \(W_2^2(\mu_0,\gamma_d)\le\log\det A\).
Since \(A^{-1/2}B\Sigma^{1/2}\) is orthogonal, \(A^{-1/2}Y\) has law
\(\mu_0\) up to an orthogonal map. By rotational invariance of \(\gamma_d\),
\[
 W_2^2(\mu_0,\gamma_d)\le\E|A^{-1/2}Y-G|^2
 =2\tr(I-A^{-1/2})\le\log\det A ,
\]
where we used \(\E[YG^\top]=I\) and \(2(1-t^{-1/2})\le\log t\) for \(t>0\).

How can we arrange that \(\E[YG^\top]=I\) for the Brenier coupling?
We need the symmetry and positivity of \(DT\) to prove \eqref{eq:cost}.
Since an affine change may destroy optimality, we choose \(B\)
and the coupling together. For a coupling of \(X\) and \(G\)
with invertible \(M=\E[XG^\top]\), take \(B=M^{-1}\).
Then \(\E[YG^\top]=I\). For fixed \(B\), minimising \(\E|Y-G|^2\)
amounts to maximising \(\E\langle Y,G\rangle\). Our coupling gives \(d\).
By invertibility of \(B\), every competing coupling gives
\(\tr(M^{-1}M')\) for some cross-covariance \(M'\) of \(X\) and \(G\). We therefore need \(\tr(M^{-1}M')\le d\) for all such \(M'\).

This is the first-order condition for maximising \(\log|\det M|\).
Mixing couplings gives convexity of the attainable set. Tightness and
uniform integrability of \(X_iG_j\) give compactness, since the marginals
have finite fourth moments. To find one invertible \(M\), take the
Brenier map \(T_X\) from \(\gamma_d\) to the law of \(X\).
Under our assumptions \(T_X\) is a smooth diffeomorphism
\citep[Corollary~1]{regular} and is bi-Lipschitz by Caffarelli's
contraction theorem applied in both directions \citep[Theorem~1]{contraction}.
Gaussian integration by parts gives
\(\E[T_X(G)G^\top]=\E DT_X(G)\succ0\).
At a maximiser of \(|\det M|\) we thus have
\[
 0\ge\left.\frac{\dd}{\dd t}\right|_{t=0^+}
 \log|\det((1-t)M+tM')|=\tr(M^{-1}M')-d .
\]
The induced coupling is optimal, so \(Y=T(G)\) by Brenier's theorem.

\section{The curvature estimate}\label{sec:curvature}
We now prove \eqref{eq:cost} for this transport. The Hessian bounds
persist under the affine change up to constants, so \(T\), like \(T_X\),
is smooth and bi-Lipschitz. The normalisation \(\E[YG^\top]=I\)
gives \(\E DT(G)=I\) by Gaussian integration by parts.

The same normalisation makes each component of \(T(G)-G\) orthogonal
to all affine functions of \(G\). Its Hermite expansion has no terms
of degree zero or one. Since the Gaussian Dirichlet form weights
each squared Hermite coefficient by its degree,
\[
 \E|T(G)-G|^2\le\tfrac12\E\|DT(G)-I\|_{\rm HS}^2 ,
\]
where \(\|\cdot\|_{\rm HS}\) is the Hilbert--Schmidt norm.
It therefore suffices to bound the right-hand side by \(-\E\log\det D^2U(Y)\).

\begin{lemma}\label{lem:curvature}
Let \(T\) be the Brenier map from \(\gamma_d\) to \(e^{-U}\dd x\),
where \(U\in C^\infty(\R^d)\) and \(cI\preceq D^2U\preceq CI\)
for some \(0<c\le C<\infty\). If \(\E DT(G)=I\), then
\begin{equation}\label{eq:curvature}
 -\E\log\det D^2U(T(G))\ge \tfrac12\E\|DT(G)-I\|_{\rm HS}^2 .
\end{equation}
\end{lemma}

\begin{proof}
Write \(J=DT\), \(K=J^{-1}\) and \(H=D^2U\circ T\). These matrix fields
are positive definite and bounded. We integrate against \(\gamma_d\)
and use spectral calculus for functions of \(J\).

Since \(\E J=I\), the right-hand side of \eqref{eq:curvature} is half
the sum of the variances of the entries of \(J\). The Gaussian Poincar\'e inequality
bounds these by integrals of squared derivatives. We seek an upper
bound on \(\E\log\det H\) in which such integrals enter with a minus sign.

To obtain derivatives of \(J\) by integration by parts, put
\(W=\nabla U\circ T\). The chain rule gives \(DW=HJ\), so for any
matrix field \(N\),
\(\tr(HJN)=\sum_{i,j}(\partial_i W_j)N_{ij}\).
If \(N\) is a function of \(J\), integrating this trace by parts
differentiates \(N\) and hence \(J\). The concavity of the log
determinant gives us precisely such a trace. For \(JN\) symmetric
and positive definite, we have
\begin{equation}\label{eq:linear}
 \log\det H\le\tr(HJN-I)-\log\det(JN).
\end{equation}
This follows by applying \(\log\det B\le\tr(B-I)\) to \(B=(JN)^{1/2}H(JN)^{1/2}\).

Following \citet{kolesnikov} and the multiplier argument of \citet{sharp},
we first compute \(\E\tr(HJN)\) for smooth compactly supported matrix
fields \(N\). A cutoff will then allow us to take \(JN\succ0\).
For \(\psi\in C_c^\infty(\R^d)\), integration by parts against \(e^{-U}\)
with test function \(\psi\circ T^{-1}\) gives
\(\E[W_j\psi]=\E\langle Ke_j,\nabla\psi\rangle\).
To integrate \((\partial_i W_j)N_{ij}\), take
\(\psi=\partial_i^*N_{ij}\), where \(\partial_i^*=x_i-\partial_i\)
is the Gaussian adjoint. Using \(\partial_k\partial_i^*=\partial_i^*\partial_k+\delta_{ik}\)
and summing over \(i,j\) gives
\begin{equation}\label{eq:test}
 \E\tr(HJN)=\E\tr(KN)+\E\sum_{i,j,k}
 (\partial_i K)_{kj}(\partial_k N)_{ij}.
\end{equation}

Since \(\partial_i K=-K(\partial_i J)K\), taking \(N=J\) gives a quadratic
form in the derivatives of \(J\) weighted by two inverse factors.
Differentiating \(J^3\) supplies two factors of \(J\), giving control
of the unweighted derivatives as well. To match the quadratic terms
near the identity in the Poincar\'e estimate below, we take the average
\[
 N=\tfrac12(J+J^3)=JP,\qquad P=p(J),\qquad p(x)=\tfrac12(1+x^2).
\]
Then \(KN=P\) and \(JN=J^2P\succ0\). Write
\(\mathcal E=\E\tr(P-HJ^2P)\) for the negative of the derivative term
in \eqref{eq:test}. Substituting in \eqref{eq:linear} gives
\[
 \E\log\det H\le\E\tr(P-I)-2\E\log\det J-\E\log\det P-\mathcal E .
\]
For \eqref{eq:curvature}, \(\mathcal E\) must also control half the
sum of the variances of the entries of \(J\). Adding this quantity
to both sides and using \(\E\tr(J-I)=0\) gives
\begin{equation}\label{eq:reduce}
 \E\log\det H+\tfrac12\E\|J-I\|_{\rm HS}^2
 \le\E\tr q(J)-\mathcal E ,
\end{equation}
where
\[
 q(x)=\tfrac12(x-1)^2+2(x-1-\log x)+p(x)-1-\log p(x).
\]
Thus \eqref{eq:curvature} will follow once we show that
\(\E\tr q(J)\le\mathcal E\).

We first use \eqref{eq:test} to express \(\mathcal E\) as a weighted sum of squares.
The tensor \(\Theta_{ijk}=\partial_k J_{ij}\) is symmetric since \(T\)
is a gradient. Differentiate \(KJ=I\) and \(N=\tfrac12(J+J^3)\)
in fixed coordinates, then rotate all three indices at each point
into an eigenbasis of \(J\) with eigenvalues \(\lambda_i\). In this basis
\[
 (\partial_i K)_{kj}=-\frac{\Theta_{ijk}}{\lambda_j\lambda_k},
 \qquad
 (\partial_k N)_{ij}=\tfrac12(1+\lambda_i^2+\lambda_i\lambda_j+\lambda_j^2)
 \Theta_{ijk}.
\]
Substitution into \eqref{eq:test} gives
\begin{equation}\label{eq:energy}
 \mathcal E=\tfrac12\E\sum_{i,j,k}
 \frac{1+\lambda_i^2+\lambda_i\lambda_j+\lambda_j^2}{\lambda_j\lambda_k}
 \Theta_{ijk}^2
 \ge\tfrac12\E\sum_{i,j,k}\left(3+\frac1{\lambda_i\lambda_j}\right)
 \Theta_{ijk}^2 .
\end{equation}
Indeed, symmetry allows us to replace \(1/(\lambda_j\lambda_k)\) by
\(1/(\lambda_i\lambda_j)\) in the sum. Each of the other three ratios
\(\lambda_i^2/(\lambda_j\lambda_k)\), \(\lambda_i/\lambda_k\) and
\(\lambda_j/\lambda_k\) has geometric mean one over permutations of
\(i,j,k\), hence arithmetic mean at least one.

To justify the use of \(N\) in \eqref{eq:test}, first test with \(\eta^2N\)
for a smooth compactly supported cutoff \(0\le\eta\le1\).
The trace terms are uniformly bounded. The first sum in \eqref{eq:energy}
with weight \(\eta^2\) controls \(\E[\eta^2|\nabla J|^2]\), where
\(|\nabla J|^2=\sum_{i,j,k}\Theta_{ijk}^2\).
Since \(K\) and \(N\) are bounded, the cutoff term is at most
\(C'\E[\eta|\nabla\eta||\nabla J|]\) in absolute value. Young's inequality
absorbs half the weighted sum at a cost of \(C''\E|\nabla\eta|^2\).
Letting \(\eta\uparrow1\) with \(\|\nabla\eta\|_\infty\to0\) gives
\(\nabla J\in L^2(\gamma_d)\), so the cutoff term tends to zero.

It remains to bound \(\E\tr q(J)\) by the weighted sum in
\eqref{eq:energy}. To see how the Gaussian Poincar\'e inequality enters
this comparison, consider first the behaviour of \(q\) near one.
We have \(q(x)\sim2(x-1)^2\) as \(x\to1\), and the equal weights in
\(N\) give the coefficient \(2\) in \eqref{eq:energy} when
\(\lambda_i=\lambda_j=1\). Thus to second order at the identity the
comparison is precisely the Poincar\'e inequality for the entries of \(J\).
Near zero, however, \(q(x)=-2\log x+O(1)\) while \((x-1)^2\) stays
bounded. To use the reciprocal weight in \eqref{eq:energy}, we apply
Poincar\'e to a function \(b(J)\) that grows in magnitude near zero.

To bound the expected trace by a variance, we pair \(b(J)\) with
\(J-I\). Since \(\E J=I\), we can centre \(b(J)\) in this product.
For any smooth \(b\colon(0,\infty)\to\R\), completing the square gives
\begin{align*}
 \E\tr[(J-I)b(J)]
 &=\E\tr[(J-I)(b(J)-\E b(J))]\\
 &\le 2\E\|J-I\|_{\rm HS}^2+\tfrac18\E\|b(J)-\E b(J)\|_{\rm HS}^2 .
\end{align*}
For \(b(x)=4(x-1)\) we have equality, and
\((x-1)b(x)-2(x-1)^2\) is the quadratic term of \(q\) at one.
We seek a function for which this expression dominates \(q\) everywhere. If
\begin{equation}\label{eq:majorant}
 q(x)\le(x-1)b(x)-2(x-1)^2,\qquad x>0 ,
\end{equation}
the quadratic terms cancel and \(\E\tr q(J)\le
\tfrac18\E\|b(J)-\E b(J)\|_{\rm HS}^2\).

\Needspace{8\baselineskip}
To apply the Gaussian Poincar\'e inequality we differentiate \(b(J)\).
Write \(b[x,y]=(b(x)-b(y))/(x-y)\) for \(x\ne y\) and \(b[x,x]=b'(x)\).
In the eigenbasis used above,
\((\partial_k b(J))_{ij}=b[\lambda_i,\lambda_j]\Theta_{ijk}\).
This follows by the product rule for polynomials and \(C^1\) approximation
on a compact interval containing the spectra of \(J\).
Applying Poincar\'e entrywise in fixed coordinates and summing the
squared derivatives in the eigenbasis gives
\[
 \E\tr q(J)\le\tfrac18\E\sum_{i,j,k} b[\lambda_i,\lambda_j]^2\Theta_{ijk}^2.
\]

\Needspace{5\baselineskip}
To bound this sum by \eqref{eq:energy}, it suffices that
\(b[x,y]^2\le4(3+1/(xy))\). For \(x<y\), Cauchy--Schwarz bounds
\(b[x,y]^2\) by the average of \(b'(u)^2\) over \([x,y]\).
Since the average of \(u^{-2}\) is \(1/(xy)\), it remains to impose
\begin{equation}\label{eq:derivative}
 b'(x)^2\le4(3+x^{-2}),\qquad x>0 .
\end{equation}

We now need a single function \(b\) satisfying both \eqref{eq:majorant}
and \eqref{eq:derivative}. Near one, \eqref{eq:majorant} forces \(b(1)=0\)
and \(b'(1)\ge4\), while \eqref{eq:derivative} gives \(b'(1)\le4\).
As \(x\downarrow0\), \eqref{eq:majorant} requires \(b(x)\le 2\log x+O(1)\).
We take \(b(1)=0\) and choose the derivative so that the difference
\(F(x)=(x-1)b(x)-2(x-1)^2-q(x)\) is convex. Specifically, let
\[
 b'(x)=3+\frac1x+\frac{(x-1)^2}{x(1+x)(1+x^2)} .
\]
The last term vanishes to second order at one and gives
\(b'(x)=2/x+O(1)\) near zero. Direct differentiation yields
\[
 F''(x)=\frac{(x-1)^2(x^2+x+2)}{x(1+x)^2(1+x^2)}\ge0 .
\]
Since \(F(1)=F'(1)=0\), this proves \eqref{eq:majorant}. For
\eqref{eq:derivative} we have
\[
 4(3+x^{-2})-b'(x)^2=
 \frac{x(x-1)^2(4+3x+6x^2+3x^3)}{(1+x)^2(1+x^2)^2}\ge0 .
\]
It follows that \(\E\tr q(J)\le\mathcal E\), proving
\eqref{eq:curvature} by \eqref{eq:reduce}.
\end{proof}

For the affine image chosen in Section~\ref{sec:normalisation} we now have
\[
 \E|Y-G|^2\le\tfrac12\E\|DT(G)-I\|_{\rm HS}^2
 \le -\E\log\det D^2U(Y).
\]
This proves \eqref{eq:cost} and hence \eqref{eq:hessian} in the smooth case.

\section{Completion of the proof of Theorem~\ref*{thm:score}}\label{sec:general}
Without the regularity assumptions on \(V\), the score may have a
singular law. For instance, \(Z=0\) almost surely if \(X\) is uniform on
a convex body. We prove the entropy identity \eqref{eq:area} directly
and pass only the Hessian bound \eqref{eq:hessian} to the limit.

\citet{fathi} used the change of variables in \eqref{eq:area} when
\(V\) is essentially continuous and \(\nabla V(X)\) has a density.
To justify it in general, we use the area formula to treat both the
regular and the singular parts of the score law.

Let \(\Omega=\operatorname{int}\{V<\infty\}\) and \(S=\nabla V\), so
\(Z=-S(X)\) almost surely. Alexandrov's theorem \citep[Theorem~6.1]{alex},
applied locally, gives a Borel set \(E\) of full measure in \(\Omega\)
where \(V\) has a second-order expansion and \(S|_E\) has derivative
\(H=D^2V\). Since \(\partial\Omega\) is null, \(X\in E\) almost surely.

On \(E\cap\{H\succ0\}\) the map \(S\) is injective. Equal gradients at
two distinct points would make \(V\) affine on the segment joining them,
contradicting the positive quadratic term in the expansion at either
endpoint. Thus the area formula \citep{area} gives two conclusions.
The image \(S(E\cap\{\det H=0\})\) is null. If \(\det H(X)>0\) almost
surely, \(Z\) has a density \(g\) satisfying
\[
 g(-S(x))\det H(x)=f(x)\qquad\text{for almost every }x\in\Omega .
\]

To justify this use of the area formula, partition \(E\) into countably many pieces
on which \(S\) is Lipschitz. For each integer \(n\ge1\) collect the \(x\in E\)
such that \(|S(y)-S(x)|\le n|y-x|\) for all \(y\in E\) with
\(|y-x|<1/n\). These sets cover \(E\) by differentiability.
They are Borel since continuity on \(E\) lets us test \(y\) on a countable
dense subset. Intersect each set with a grid of cubes of diameter less
than \(1/n\) and remove overlaps. By Rademacher's theorem and the
Lebesgue density theorem, a Lipschitz extension of \(S\) from each
piece has derivative \(H\) almost everywhere on that piece.

For the entropy identity we must check that
\(\E\log^+\det H(X)<\infty\). To integrate the Jacobian using the
area formula, we weight it by an integrable function of \(S\) and use
\(\log^+\det H\le |S|+e^{-|S|}\det H\).
Log-concavity gives \(f(x)\le ae^{-\alpha|x|}\) for some \(a,\alpha>0\),
so \(h(X)\) is finite.
Along each line the variation of \(f\) in \(\Omega\) is at most twice
its supremum on the line by unimodality. Thus for each coordinate \(i\),
\[
 \E|S_i(X)|=\int_\Omega|\partial_i f(x)|\dd x
 \le 2a\int_{e_i^\perp}e^{-\alpha|z|}\dd z<\infty .
\]
For the second term the area formula gives
\(\E[e^{-|S(X)|}\det H(X)]\le a\int_{\R^d}e^{-|z|}\dd z<\infty\).

If \(\det H(X)=0\) with positive probability, the law of \(Z\) charges
a null set and both sides of \eqref{eq:area} are \(-\infty\).
Otherwise, taking logarithms in the density formula and integrating
against \(f\) proves \eqref{eq:area}.

It remains to prove the Hessian bound \eqref{eq:hessian}.
We may assume that \(\E\log\det H(X)\) is finite, since otherwise
the inequality is immediate.
We choose smooth approximations for which the covariance and Wasserstein
terms converge. It then suffices to bound \(\E\log\det H(X)\) by the lower
limit of the corresponding expectations.

Gaussian convolution makes the potential smooth and bounds its
Hessian from above. To apply Fatou's lemma we also need a lower bound
on the log determinant as the smoothing vanishes. We therefore add
a quadratic term to the smoothed potential and remove it last.
For \(\phi_s=N(0,sI)\), with \(\phi_0=\delta_0\), set
\[
 f_{\varepsilon,s}(x)\propto(f*\phi_s)(x)e^{-\varepsilon|x|^2/2},
 \qquad \varepsilon,s\ge0 .
\]
For \(s>0\), the convolution is log-concave by Pr\'ekopa's theorem,
while \(e^{|x|^2/(2s)}(f*\phi_s)(x)\) is log-convex as a Laplace
transform. Hence
\[
 \varepsilon I\preceq H_{\varepsilon,s}\coloneqq-D^2\log f_{\varepsilon,s}
 \preceq(\varepsilon+1/s)I .
\]
In particular, \eqref{eq:hessian} holds for \(f_{\varepsilon,s}\) whenever
\(\varepsilon,s>0\).

For the covariance and Wasserstein terms we need convergence of second moments.
As \(s\downarrow0\) and then \(\varepsilon\downarrow0\), the densities
converge almost everywhere, first to \(f_{\varepsilon,0}\) and then to \(f\).
For \(0\le\varepsilon,s\le1\) they have a common exponential bound.
Indeed, take \(G\sim\gamma_d\) independent of \(X\).
Then \((f*\phi_s)(x)\le ae^{-\alpha|x|}\E e^{\alpha|G|}\), and the normalising integral
\(\E\exp(-\varepsilon|X+\sqrt s\,G|^2/2)\) is positive and continuous
on \([0,1]^2\). Thus the covariance matrices converge, as do the
standardised laws in \(W_2\).

\Needspace{11\baselineskip}
To estimate the log determinant, fix \(0<\varepsilon\le1\). At each \(x\in E\) we have
\(H_{\varepsilon,s}(x)\to H(x)+\varepsilon I\) as \(s\downarrow0\).
Indeed, the quadratic expansion of \(f(x-z)\) has remainder
\(r_x(z)=o(|z|^2)\). Boundedness of \(f\) gives
\(|r_x(z)|\le C_x|z|^2\) globally. In the second derivatives of the
convolution this remainder contributes
\[
 \int_{\R^d}\frac{r_x(\sqrt s\,u)}s(uu^\top-I)\,\phi_1(\mathrm du)=o(1)
\]
by the substitution \(z=\sqrt s\,u\) and dominated convergence.
The first derivatives converge similarly.

\Needspace{10\baselineskip}
Since \(H_{\varepsilon,s}\succeq\varepsilon I\), we can apply Fatou's lemma to
\(f_{\varepsilon,s}(\log\det H_{\varepsilon,s}-d\log\varepsilon)\ge0\).
Keeping only the contribution from \(\Omega\) in the limit and using
\(\int_\Omega f_{\varepsilon,0}=1\), we obtain
\[
 \liminf_{s\downarrow0}\int f_{\varepsilon,s}\log\det H_{\varepsilon,s}
 \ge\int_\Omega f_{\varepsilon,0}\log\det(H+\varepsilon I)
 \ge\int_\Omega f_{\varepsilon,0}\log\det H .
\]
\Needspace{5\baselineskip}
As \(\varepsilon\downarrow0\), \(f_{\varepsilon,0}/f\) remains bounded on
\(\Omega\) and tends to one. Since \(\log\det H\) is integrable against
\(f\), the last integral converges to \(\E\log\det H(X)\).
Taking the lower limit in the smooth bound as \(s\downarrow0\) and
then letting \(\varepsilon\downarrow0\) proves \eqref{eq:hessian}.
By \eqref{eq:area} this gives \eqref{eq:main}. Equality in the entropy
comparison forces \(W_2(\mu_0,\gamma_d)=0\), so \(X\) is Gaussian.
\qed

\section{Sharpness}
We now show that both exponents in \eqref{eq:main} are sharp.
To see this, let \(Y\sim\operatorname{Gamma}(n,1)\)
with shape \(n>1\) and rate one.
Then \(X=(Y-n)/\sqrt n\) is isotropic and log-concave,
and its potential satisfies \(V''(X)=n(n-1)/Y^2\).
By \eqref{eq:area} and
\(\E\log Y=(\log\Gamma)'(n)\),
\[
 h(X)-h(Z)=2(\log\Gamma)'(n)-\log(n(n-1)).
\]
The terms of order \(1/n\) cancel. Indeed, the
\href{https://dlmf.nist.gov/5.11\#E2}{digamma expansion} gives
\[
 2(\log\Gamma)'(n)=2\log n-\frac1n-\frac1{6n^2}+O(n^{-4}),
 \qquad \log(n(n-1))=2\log n-\frac1n-\frac1{2n^2}+O(n^{-3}).
\]
Thus the gap is asymptotic to \(1/(3n^2)\), and \eqref{eq:main} gives
\(W_2(\mathcal L(X),\gamma_1)=O(n^{-1/2})\).

For a matching lower bound, we compare the third moments since the
first two agree.
For any coupling with \(G\sim\gamma_1\), Cauchy--Schwarz gives
\[
 2/\sqrt n=\E(X^3-G^3)\le
 (\E|X-G|^2)^{1/2}\big(\E(X^2+XG+G^2)^2\big)^{1/2}.
\]
Since \(\E X^4=3+6/n\) and \(\E G^4=3\), the second factor is bounded
uniformly in \(n\) and the coupling. Hence
\(W_2(\mathcal L(X),\gamma_1)\ge c/\sqrt n\) for an absolute \(c>0\).
A lower bound on the gap by a fixed positive multiple of \(W_2^p\)
would therefore imply \(n^{-p/2}=O(n^{-2})\), hence \(p\ge4\).

The same example tests the dependence on dimension. Fix \(n\) and take
\(d\) independent copies of \(X\). The entropy gap is multiplied by \(d\),
whereas \(W_2^4\) is multiplied by \(d^2\) since \(W_2^2\) is additive
over products. Thus the order \(1/d\) in \eqref{eq:main} is optimal.

\clearpage
\singlespacing
\section*{Acknowledgements}
\addcontentsline{toc}{section}{Acknowledgements}
GPT-6.3 Astra was used to assist with the literature search and to check and refine the arguments.

\phantomsection
\addcontentsline{toc}{section}{References}
\hypersetup{urlcolor=black}
\setlength{\parskip}{0pt plus .4pt}
\small
\setlength{\bibsep}{5pt plus 1pt}

\end{document}